\documentclass[11pt,reqno]{amsart}
\usepackage{amsmath,amssymb,amsthm}
\usepackage[a4paper,textwidth=15cm,textheight=23.3cm,centering]{geometry}

\usepackage{booktabs}
\usepackage{tikz}

\usepackage[protrusion=true,expansion=true]{microtype}
\usepackage{tabularx}
\usepackage{etoolbox}
\newcolumntype{L}[1]{>{\raggedright\arraybackslash}p{#1}}
\newcolumntype{Y}{>{\raggedright\arraybackslash}X}
\makeatletter
\def\section{\@startsection{section}{1}%
  \z@{1.05\linespacing\@plus.3\linespacing}{.65\linespacing}%
  {\normalfont\scshape\centering}}
\def\subsection{\@startsection{subsection}{2}%
  \z@{.78\linespacing\@plus.25\linespacing}{-.5em}%
  {\normalfont\bfseries}}
\def\thm@space@setup{%
  \thm@preskip=10pt plus 3pt minus 2pt%
  \thm@postskip=8pt plus 2pt minus 1pt%
}
\patchcmd{\proof}{\topsep6\p@\@plus6\p@}{\topsep9\p@\@plus2\p@\@minus\p@}{}{}
\AtBeginDocument{%
  \linespread{1.04}\selectfont
  \abovedisplayskip=10pt plus 3pt minus 2pt%
  \belowdisplayskip=10pt plus 3pt minus 2pt%
  \abovedisplayshortskip=5pt plus 2pt%
  \belowdisplayshortskip=7pt plus 2pt minus 1pt%
}
\makeatother

\usepackage[colorlinks=true,urlcolor=blue,
citecolor=red,linkcolor=blue,linktocpage,pdfpagelabels,
bookmarksnumbered,bookmarksopen]{hyperref}

\usepackage[hyperpageref]{backref}

\hypersetup{pdftitle={Infinitely many solutions for a nonhomogeneous Kirchhoff problem with vanishing coefficients and a nonnegative source},pdfauthor={Edcarlos D. da Silva and Joao R. Santos Junior}}
\newtheorem{theorem}{Theorem}[section]
\newtheorem{proposition}[theorem]{Proposition}
\newtheorem{lemma}[theorem]{Lemma}
\newtheorem{remark}[theorem]{Remark}
\newtheorem{corollary}[theorem]{Corollary}
\theoremstyle{definition}
\newtheorem{example}[theorem]{Example}
\numberwithin{equation}{section}
\newcommand{\R}{\mathbb R}
\newcommand{\E}{\mathcal E}
\newcommand{\ind}{\mathbf 1}
\newcommand{\dx}{\,dx}
\title[Infinitely many solutions for a Kirchhoff problem]{Infinitely many solutions for a nonhomogeneous Kirchhoff problem with vanishing coefficients and a nonnegative source}
\author{Edcarlos D. da Silva}
\address{Edcarlos D. da Silva, Instituto de Matem\'atica e Estat\'istica, Universidade Federal de Goi\'as, Goi\^ania, GO, Brazil}
\email{edcarlos@ufg.br}
\author{Jo\~ao R. Santos J\'unior}
\address{Jo\~ao R. Santos J\'unior, Faculdade de Matem\'atica, Instituto de Ci\^encias Exatas e Naturais, Universidade Federal do Par\'a, Bel\'em, PA, Brazil}
\email{joaojunior@ufpa.br}
\thanks{Edcarlos D. da Silva and Jo\~ao R. Santos J\'unior were partially supported by CNPq (Brazil) through Research Productivity Grants Nos.~310440/2025-4 and 304340/2025-1, respectively.}
\date{}
\begin{document}
\begin{abstract}
We study a nonhomogeneous Kirchhoff equation with zero Dirichlet boundary conditions and a prescribed nonnegative, nonzero source. We characterize strong solvability and prove that, whenever a solution exists, it is unique if and only if the common zero set of the two coefficients has measure zero. If this set has positive measure, even with empty interior, the same source admits uncountably many positive superharmonic solutions at every prescribed Dirichlet energy above a sharp threshold. At the threshold there is exactly one superharmonic solution. The multiplicity at fixed energy arises because the equation leaves the Laplacian undetermined on the common zero set.
\end{abstract}
\maketitle

\section{Introduction and main result}

Consider a homogeneous elastic string of length $L$, held at both ends, and let $w(x,\tau)$ denote its transverse displacement at time $\tau$. In d'Alembert's wave equation the tension is fixed at its equilibrium value. Yet a deflected string must span the same distance between its endpoints along a longer curve. For small slopes its increase in length is
\[
 \int_0^L\!\left(\sqrt{1+w_x^2}-1\right)\,dx
 \simeq \frac12\int_0^L w_x^2\,dx .
\]
Kirchhoff's model \cite{Kirchhoff} retains the increase in tension caused by this elongation. After division by the mass per unit length, the equation for free vibrations takes the form
\[
 w_{\tau\tau}=\left(a+b\int_0^L w_x^2\,dx\right)w_{xx},\qquad a,b>0 .
\]
Here $a$ gives the contribution from the initial tension and $b$ measures the response to stretching. Thus a deflection on one part of the string changes the restoring force elsewhere. For an elastic membrane held along its boundary, the corresponding isotropic model uses $\int_\Omega|\nabla w|^2\,dx$, twice the leading-order increase in area, and the Laplacian in place of the second derivative.

On bounded domains, Alves, Corr\^ea and Ma \cite{ACM} studied positive solutions of the stationary Dirichlet problem with a scalar Kirchhoff law and a subcritical reaction $f(x,u)$. Liang, Li and Shi \cite{LLS} related the existence and bifurcation of positive solutions to the behavior of the reaction near zero and at infinity. Naimen \cite{Naimen} treated the critical growth problem in dimension four. For a prescribed load, the homogeneous problem admits a particularly simple description.

Under a prescribed time-independent transverse load $h=h(x)$, write $\E(u)=\int_\Omega|\nabla u|^2\dx$ for the Dirichlet energy of an equilibrium displacement. When $a,b$ are positive constants, the stationary equation $-(a+b\E(u))\Delta u=h$ with zero boundary values has exactly one solution, even for a load that changes sign. Indeed, let $v$ solve $-\Delta v=h$ with the same boundary values. An equilibrium of energy $t$ must equal $v/(a+bt)$, so its energy is determined by
\[
 t(a+bt)^2=\E(v).
\]
The left-hand side increases strictly from zero to infinity on $[0,\infty)$. Its unique root for the prescribed right-hand side gives the equilibrium. For the weak formulation with an arbitrary load in $H^{-1}(\Omega)$, see Precup and Stan \cite{PS}.

What changes if the string is made of a nonhomogeneous material? In the model of Figueiredo, Morales-Rodrigo, Santos J\'unior and Su\'arez \cite[Section~2]{FMSS}, the coefficients of the restoring force can vary along the string. The same total elongation then enters the equation at every point, but its contribution to the local acceleration depends on position. The stationary problem in a bounded connected domain $\Omega\subset\R^N$ with $C^{1,1}$ boundary is
\begin{equation}\label{P}
\begin{cases}
-\bigl(a(x)+b(x)\E(u)\bigr)\Delta u=h(x)&\text{in }\Omega,\\
u=0&\text{on }\partial\Omega .
\end{cases}
\end{equation}
The prescribed source is independent of $u$ throughout. The first treatment of this spatially dependent affine law that we are aware of is \cite{FMSS}. For H\"older continuous coefficients with $a\geq a_0>0$ and $b\geq0$, the authors proved existence for every $h\in L^\infty(\Omega)$. They also proved uniqueness whenever $h\geq0$ or $h\leq0$ almost everywhere \cite[Section~3]{FMSS}.

For a sign-changing load, Redwan, Santos J\'unior and Su\'arez \cite{RSS} obtained uniqueness under sufficient conditions on the positive coefficients. For instance, uniqueness holds for every H\"older continuous load if $c=a/b$ is constant. For smooth nonconstant $c$, one sufficient condition is $\Delta c\geq 2|\nabla c|^2/c$ throughout $\Omega$. Their results left open whether a single prescribed load could produce several equilibria outside their uniqueness criteria. Santos J\'unior \cite{JRS} answered this question by constructing smooth strictly positive coefficients and a smooth sign-changing load for which there are exactly three nondegenerate classical solutions. At any fixed energy $t$, the coefficient $a+tb$ is positive everywhere, so the Poisson equation determines just one profile. The three equilibria therefore have different energies.

We ask whether a single \emph{nonnegative} load can give several positive equilibria, and whether those equilibria can even have the \emph{same energy}. To this end we take $a,b,h\in C(\overline\Omega)$, with $a,b\geq0$ and $h\not\equiv0$, and allow the coefficients to vanish together. Write
\[
 Z=\{x\in\Omega:a(x)=b(x)=0\}.
\]
For every $t>0$, $a+tb$ vanishes precisely on $Z$. Away from $Z$, prescribing $t$ determines $-\Delta u=h/(a+tb)$. On $Z$, the equation requires $h=0$ almost everywhere and leaves $-\Delta u$ undetermined. In the membrane interpretation, both contributions to the restoring force vanish on $Z$, so the balance law there leaves the local curvature undetermined wherever the applied load also vanishes. The boundary condition and the total deformation still constrain the shape of the membrane as a whole. The question is how much of this freedom survives the constraint $\E(u)=t$. It differs from the energy degeneracy studied by Santos J\'unior and Siciliano \cite{SS} (see also the corrigendum \cite{corr}), where a scalar Kirchhoff law vanishes at selected energies and the reaction depends on $u$. Here the degeneracy occupies the same spatial set at every positive energy.

The mechanism is simple. On $Z$ the equation imposes no condition on $-\Delta u$, so at a fixed energy the Poisson datum is free on $Z$, and the constraint $\E(u)=t$ alone does not pin it down. The question is how much of this freedom survives.

The present article fills this gap. We keep the spatially dependent affine law of \cite{FMSS} but allow the two coefficients to vanish together on a set \(Z\) of possibly positive measure. We characterize strong solvability by \eqref{compat} and prove that, once this condition holds, the measure of \(Z\) decides between uniqueness and multiplicity: if \(|Z|=0\) the source determines a unique positive solution, while if \(|Z|>0\) the same nonnegative source admits uncountably many positive superharmonic solutions at every energy above a sharp threshold \(t_0\), with exactly one at \(t_0\). The multiplicity at fixed energy arises because the equation leaves the Laplacian undetermined on \(Z\). This mechanism is absent from the works cited above, where either the coefficient \(a+tb\) is positive everywhere or the degeneracy is scalar or asymptotic rather than spatial.

Degeneracy of the nonlocal coefficient has itself received attention.
Ambrosetti and Arcoya \cite{AA} studied elliptic Kirchhoff equations
whose nonlocal term may vanish at the origin, and employed global
bifurcation to construct branches of positive solutions. In that
setting the coefficient depends only on the energy, so that once the
energy is fixed the profile is still determined by the equation. The
degeneracy considered here is of a different nature: it is spatial and
persistent, occupying the same set $Z$ at every positive energy, and it
is precisely this feature that leaves the Laplacian undetermined on $Z$.

Fix $p>\max\{N,2\}$, with $p<\infty$, and put
\[
 X_p=W^{2,p}(\Omega)\cap W^{1,p}_0(\Omega).
\]
A strong solution is a function $u\in X_p$ satisfying the product equation \eqref{P} almost everywhere. We call $u$ positive if its continuous representative satisfies $u(x)>0$ for every $x\in\Omega$. Throughout, $|Z|$ denotes Lebesgue measure. Division by the diffusion coefficient away from $Z$ requires control of the resulting Poisson datum. Its integrability can be checked at a single reference energy. This leads to the condition
\begin{equation}\label{compat}
 h=0\quad\text{a.e. on } Z,\qquad
 \int_{\Omega\setminus Z}\frac{|h(x)|^p}{(a(x)+b(x))^p}\dx<\infty .
\end{equation}

Once this condition is met, the measure of $Z$ determines whether the prescribed source determines its solution uniquely.

\begin{theorem}\label{main}
Suppose $h\geq0$, $h\not\equiv0$. Problem \eqref{P} has a strong solution if and only if \eqref{compat} holds. Whenever \eqref{compat} holds, the following alternatives are exhaustive.
\begin{enumerate}
\item If $|Z|=0$, there is exactly one strong solution, and it is positive.
\item If $|Z|>0$, there are uncountably many positive strong solutions. Moreover, there is a number $t_0>0$ such that for each $T>t_0$ uncountably many of these solutions satisfy $\E(u)=T$ and $-\Delta u\geq0$ a.e. in $\Omega$.
\end{enumerate}
\end{theorem}

\begin{remark}\label{rem:individual}
The criterion in Theorem~\ref{main} concerns the \emph{common} zero set $Z$. Either coefficient may vanish on a set of positive measure without destroying uniqueness, provided the other is positive there and their common zeros have measure zero. A simple example illustrates the point. On $\Omega=(-1,1)$ take
\[
 a(x)=\begin{cases}1,&x>0,\\0,&x\le0,\end{cases}
 \qquad
 b(x)=\begin{cases}0,&x\ge0,\\1,&x<0.\end{cases}
\]
Then $a$ vanishes on $(-1,0]$ and $b$ vanishes on $[0,1)$, so $Z=\{0\}$ and $|Z|=0$. Both coefficients are discontinuous at $0$, so we apply Proposition~\ref{measurable}. For $h\equiv1$ the requirement $h=0$ a.e. on $Z$ is automatic, and $a+b=1$ off $Z$. Therefore
\[
 \int_{\Omega\setminus Z}\frac{|h|^p}{(a+b)^p}\dx
 =\int_{-1}^{0}1\dx+\int_{0}^{1}1\dx
 =2<\infty .
\]
By Proposition~\ref{measurable} there is exactly one strong solution, and it is positive. The frozen datum is $q_t=\ind_{(0,1)}+t^{-1}\ind_{(-1,0)}$, and the scalar consistency equation $\Phi_0(t)=t$ reduces to
\[
 24t^3-5t^2-6t-5=0 .
\]
Its unique positive root is $t_0\approx0.821434$, and the solution is $u=Gq_{t_0}$. Thus uniqueness survives even though each coefficient vanishes on an interval. What matters is not the size of the individual zero sets, but whether they overlap.
\end{remark}

\begin{remark}\label{rem:geometry-intro}
The geometry of $Z$ affects the regularity of the solutions, not only
their number. If $Z$ has nonempty interior, it can support smooth
perturbations of the free datum $g$ in \eqref{representation}. If $Z$
has empty interior, the Laplacian of a classical solution at fixed
energy is determined by its values on the dense set $\Omega\setminus Z$.
This does not force $g=0$ and does not determine the $L^p$ datum on a
set $Z$ of positive measure for a general strong solution. In the Cantor
example of Section~\ref{sec:examples}, there is one classical solution
alongside uncountably many strong solutions.
\end{remark}

\begin{remark}\label{rem:comparison}
When the coefficients are strictly positive, freezing the energy
determines the profile completely through $u=G(h/(a+tb))$, so
multiplicity at a fixed energy is impossible. The same holds for the
scalar degeneracy of \cite{SS,corr}: the nonlocal coefficient vanishes
at isolated energies, but the reaction depends on $u$ and the profile
remains determined by the equation. Here the degeneracy is
\emph{spatial and persistent}: the same set $Z$ is free at every energy
$t>0$, which is precisely what allows $-\Delta u$ to be prescribed on
$Z$ independently of $t$. This is the mechanism behind the multiplicity
at fixed energy in Theorem~\ref{main}.
\end{remark}

The threshold in Theorem~\ref{main} concerns the measure of the \emph{common} zero set. Either coefficient may vanish on an open set without destroying uniqueness if the other is positive there and their common zeros have measure zero. Conversely, a common zero set of positive measure suffices even when it contains no open set. The criterion is sharp. On $\Omega=(-1,1)$ take $a(x)=b(x)=|x|$ and $h(x)=|x|^{1-\gamma}$, with $0<\gamma<1$. Then $Z=\{0\}$ and $h/(a+b)=|x|^{-\gamma}/2$ away from zero. The compatibility condition \eqref{compat} reduces to $\gamma<1/p$: below this threshold there is exactly one positive strong solution, while for $\gamma\ge1/p$ there is none in $X_p$, the integral diverging logarithmically at the endpoint. Thus pointwise compatibility at the common zero does not suffice, while boundedness of the quotient would exclude the entire solvable range in this example. To our knowledge, this gives the first exact criterion for multiplicity with a prescribed nonnegative load in this spatially degenerate affine problem. In particular, once \eqref{compat} holds, degeneracy alone can produce uncountably many equilibria with both the load and the Dirichlet energy prescribed.

Multiplicity persists when $h$ changes sign. Under \eqref{compat}, if $|Z|>0$, there are uncountably many strong solutions at each sufficiently large prescribed energy (Proposition~\ref{signed} and Corollary~\ref{large}). We emphasize the case $h\geq0$ because it isolates the effect of the common zeros. For the strictly positive coefficients considered by Santos J\'unior \cite{JRS}, a change of sign in $h$ is necessary for multiplicity: the uniqueness theorem of Figueiredo, Morales-Rodrigo, Santos J\'unior and Su\'arez \cite[Section~3]{FMSS} applies to every source of one sign. Once the coefficients vanish together on a set of positive measure, even a nonnegative source can give uncountably many positive solutions at the same energy.

Proposition~\ref{same} determines the energy levels more precisely. When $|Z|>0$, the superharmonic solutions realize exactly $[t_0,\infty)$, with a unique profile at $t_0$. Proposition~\ref{selection} gives this endpoint a second interpretation: replacing $a$ by $a+\varepsilon$ and keeping $h$ fixed selects that profile in the $W^{2,p}$ limit. A perturbation of the load tending to zero in $L^p$ can select any other superharmonic solution.

Section~\ref{sec:frozen} establishes the representation at fixed energy and the compatibility condition. Section~\ref{sec:positive} proves Theorem~\ref{main} and determines the superharmonic energy levels. Section~\ref{sec:selection} studies regularization, and Section~\ref{sec:examples} illustrates the results, including distinct reflected profiles for symmetric data. Section~\ref{sec:signed} treats loads of arbitrary sign. Section~\ref{sec:geometry} examines measurable coefficients and an example where a negative nonlocal coefficient produces multiplicity at an isolated energy. Section~\ref{sec:measure} closes with a one-dimensional formulation in which the Laplacian is a measure and two common zeros suffice for multiplicity at fixed energy.

\begin{table}[htbp]
\centering
\caption{Comparison with the cited literature. The last row is the
present article.}
\label{tab:comparison}
\small
\setlength{\tabcolsep}{4.5pt}
\renewcommand{\arraystretch}{1.23}
\begin{tabularx}{\linewidth}{@{}L{1.95cm}L{2.90cm}L{2.35cm}L{2.15cm}Y@{}}
\toprule
Work & Coefficients $a(x),b(x)$ & Source $h$ & Zeros of $a,b$ & Conclusion \\
\midrule
\cite{PS}
& $a,b>0$ constant
& $h\in H^{-1}$ arbitrary
& none
& Existence and uniqueness for every source \\
\addlinespace
\cite{FMSS}
& $a,b\in C(\overline\Omega)$, $a\geq a_0>0$, $b\geq0$
& $h\in L^\infty$ arbitrary
& $a$ never vanishes; $b$ may
& Existence for every $h$; uniqueness if $h\geq0$ or $h\leq0$ a.e. \\
\addlinespace
\cite{RSS}
& $a,b>0$ H\"older, conditions on $c=a/b$
& $h$ H\"older arbitrary
& $a,b>0$ everywhere
& Uniqueness under sufficient conditions on $c$ \\
\addlinespace
\cite{JRS}
& $a,b>0$ smooth, strictly positive
& $h$ smooth, sign-changing
& $a,b>0$ everywhere
& Exactly three nondegenerate classical solutions, at distinct energies \\
\addlinespace
\cite{SS,corr}
& scalar $M(t)$ vanishing at isolated energies
& reaction $f(x,u)$
& scalar degeneracy in $t$
& Multiplicity tied to the zero of $M$; profile still determined by the equation \\
\addlinespace
\cite{AA}
& scalar $M(t)$ with $M(0)=0$
& reaction $f(x,u)$
& scalar degeneracy at $t=0$
& Global bifurcation branches of positive solutions; profile determined at fixed energy \\
\addlinespace
\cite{ASS}
& scalar $M(t)$ with $K$ prescribed zeros
& reaction $f(x,u)$
& scalar degeneracy at $K$ energies
& At least $K$ positive solutions \\
\midrule
\textbf{This article}
& $a,b\geq0$, measurable and finite a.e.; may vanish \emph{together} on $Z$ (Proposition~\ref{measurable})
& $h\in C(\overline\Omega)$, $h\geq0$ nonzero (also sign-changing, Section~\ref{sec:signed})
& $Z=\{a=b=0\}$ of possibly positive measure
& Solvability $\iff$ \eqref{compat} (sharp). If $|Z|=0$: uniqueness. If $|Z|>0$: uncountably many positive solutions; for each $T>t_0$, uncountably many with $\mathcal{E}(u)=T$ and $-\Delta u\geq0$; exactly one at $t_0$ \\
\bottomrule
\end{tabularx}
\end{table}

\begin{remark}\label{rem:contributions}
The contribution of this article is threefold. First, it provides a
sharp solvability criterion for \eqref{P} when the two coefficients may
vanish together, namely condition \eqref{compat}, which is necessary and
sufficient and whose threshold is attained in the example
$a=b=|x|$, $h=|x|^{1-\gamma}$ of Section~\ref{sec:examples}. Second, it
identifies the measure of the common zero set $Z$ as the exact
parameter separating uniqueness from multiplicity: $|Z|=0$ forces a
unique positive solution, while $|Z|>0$ produces uncountably many. Third,
and most importantly, it shows that when $|Z|>0$ the multiplicity
persists \emph{at fixed Dirichlet energy} for every $T>t_0$, with
exactly one superharmonic profile at the threshold $t_0$. This last
phenomenon is absent from \cite{FMSS,RSS,JRS}, where $a+tb$ is positive
everywhere and the profile is uniquely determined by the energy, and
from \cite{SS,corr,AA,ASS}, where the degeneracy is scalar and isolated
in $t$ rather than spatial and persistent.
\end{remark}

\section{The frozen equation and compatibility}\label{sec:frozen}

We first prescribe the energy $t$ independently of the unknown. This determines the Laplacian on $\Omega\setminus Z$. To recover a solution of the original equation, we must identify the admissible data on $Z$ and determine when the resulting Dirichlet solution has energy $t$.

Let $G:L^p(\Omega)\to X_p$ denote the inverse of the Dirichlet Laplacian $-\Delta$. Global Dirichlet regularity gives $\|Gf\|_{W^{2,p}}\leq C\|f\|_p$; see Gilbarg and Trudinger \cite[Chapter~9]{GT}. The weak comparison principle gives $Gf_1\leq Gf_2$ whenever $f_1\leq f_2$. If $f\geq0$ is nonzero, then $Gf>0$ in $\Omega$ by the strong maximum principle. To compare the energies of solutions corresponding to ordered nonnegative data, we use the identity
\begin{equation}\label{energy}
 \E(Gf)=\int_\Omega f\,Gf\dx .
\end{equation}
Indeed, $Gf\in H^1_0(\Omega)$ and it can be used as a test function in the weak Dirichlet equation.

The following representation separates the compatibility imposed on the source from the scalar equation that remains to be solved.

\begin{lemma}\label{reduction}
Existence of a strong solution implies \eqref{compat}, for either sign of $h$ and also for sign-changing $h$. Under \eqref{compat}, for $t>0$ define
\[
 q_t(x)=
 \begin{cases}
 h(x)/(a(x)+t b(x)),&x\in\Omega\setminus Z,\\
 0,&x\in Z.
 \end{cases}
\]
Then $t\mapsto q_t$ is continuous from $(0,\infty)$ into $L^p(\Omega)$. The strong solutions of \eqref{P} are exactly the functions
\begin{equation}\label{representation}
 u=G(q_t+g),\qquad t=\E(G(q_t+g)),\qquad
 g\in L^p(\Omega),\quad g=0\ \text{a.e. on }\Omega\setminus Z .
\end{equation}
For each solution the pair $(t,g)$ is unique as an element of $(0,\infty)\times L^p(\Omega)$.
\end{lemma}

\begin{proof}
Let $u$ solve \eqref{P} and $t=\E(u)$. If $t=0$, the zero boundary values imply $u=0$, which contradicts $h\not\equiv0$. On $Z$ the equation gives $h=0$ almost everywhere. On its complement we have
\[
 \frac{h}{a+b}=\frac{a+tb}{a+b}(-\Delta u),\qquad
 \min\{1,t\}\leq\frac{a+tb}{a+b}\leq\max\{1,t\}.
\]
Since $\Delta u\in L^p(\Omega)$, this proves \eqref{compat}. Conversely, under \eqref{compat} we have
\begin{equation}\label{domination}
 |q_t|\leq\frac{|q_1|}{\min\{1,t\}}.
\end{equation}
Pointwise convergence and local domination by an $L^p$ function give the asserted continuity. For a solution, $g=(-\Delta u)\ind_Z$ gives \eqref{representation} by uniqueness of the Poisson problem. Conversely, multiply $-\Delta u=q_t+g$ by $a+tb$. The product equals $h$ off $Z$, and both sides vanish almost everywhere on $Z$. The energy identity in \eqref{representation} now gives \eqref{P}. Finally, $u$ determines both its energy and its Laplacian, hence the pair.
\end{proof}

\section{Positive solutions and their energies}\label{sec:positive}

We now use the sign of the source twice. First it gives a unique energy for each nonnegative choice of the Laplacian datum on $Z$. We can then reverse the question and determine which choices give the same energy.

Assume throughout this section that \eqref{compat} holds and $h\geq0$ is nonzero. For a nonnegative $g\in L^p(\Omega)$ vanishing a.e. off $Z$, set
\[
 v_{t,g}=G(q_t+g),\qquad \Phi_g(t)=\E(v_{t,g}).
\]
Thus $g$ prescribes the value of $-\Delta u$ on $Z$. A separate scalar consistency equation must be solved for each such prescription.

\begin{lemma}\label{fixed}
For every such $g$ there is a unique $t_g>0$ satisfying $\Phi_g(t_g)=t_g$. The resulting solution $v_{t_g,g}$ is positive. Distinct choices of $g$ in $L^p(\Omega)$ give distinct solutions.
\end{lemma}

\begin{proof}
Continuity of $\Phi_g$ follows from Lemma~\ref{reduction} and boundedness of $G$. For $0<t_1<t_2$ the nonnegative functions $q_{t_i}+g$ are ordered, with the larger datum at $t_1$. The corresponding Poisson solutions are ordered in the same way. Formula \eqref{energy} gives
\[
 \Phi_g(t_2)=\int_\Omega(q_{t_2}+g)v_{t_2,g}\dx
 \leq\int_\Omega(q_{t_1}+g)v_{t_1,g}\dx=\Phi_g(t_1).
\]
The number $\Phi_g(1)$ is positive because $q_1$ is nonnegative and nonzero. Thus $\Phi_g(t)-t>0$ for $0<t<\min\{1,\Phi_g(1)\}$ and $\Phi_g(t)-t<0$ for $t>\max\{1,\Phi_g(1)\}$. Continuity and strict decrease of this difference yield the unique root. Positivity follows from the strong maximum principle applied to $q_{t_g}+g$. Injectivity follows from the last assertion of Lemma~\ref{reduction}.
\end{proof}

Let $t_0$ denote the root for $g=0$. Among solutions with $-\Delta u\geq0$, it is the smallest energy. Indeed, for $g\geq0$ we have $\Phi_g(t)\geq\Phi_0(t)$ by comparison and \eqref{energy}, so $t_g\geq t_0$. We next determine how many profiles can have a given energy above this threshold.

\begin{proposition}\label{same}
If $|Z|>0$, the energies of the superharmonic strong solutions form $[t_0,\infty)$. At $t_0$ there is exactly one such solution. At each $T>t_0$ there are uncountably many, all positive.
\end{proposition}

\begin{proof}
Fix $T\geq t_0$. Write $v=Gq_T$ and take any nonzero $k\geq0$ in $L^p(\Omega)$ vanishing a.e. off $Z$. Put $w=Gk$. To attain the prescribed energy while changing the datum only on $Z$, we vary its amplitude along the ray $sk$. For $s\geq0$,
\begin{equation}\label{quadratic}
 \E(v+sw)=\Phi_0(T)+2s\int_\Omega k v\dx+s^2\E(w).
\end{equation}
Integration by parts gives the middle term. Since $v>0$ in $\Omega$ and $k$ is nonzero, its integral is strictly positive. Also $\E(w)>0$. Hence \eqref{quadratic} is strictly increasing in $s$ and tends to infinity. If $T=t_0$, every nonzero nonnegative prescription raises the energy above $t_0$, proving uniqueness at the threshold. If $T>t_0$, monotonicity yields $\Phi_0(T)\leq t_0<T$. There is a unique $s=s(k,T)>0$ such that \eqref{quadratic} equals $T$. Lemma~\ref{reduction} gives a solution with energy $T$ and $-\Delta u=sk$ on $Z$.

Lebesgue measure is nonatomic, so choose disjoint measurable subsets $Z_1,Z_2\subset Z$, each of positive measure. The functions $k_r=\ind_{Z_1}+r\ind_{Z_2}$, $0<r<1$, are pairwise nonproportional. Consequently the prescriptions $s(k_r,T)k_r$ are pairwise distinct, and so are the corresponding positive solutions.
\end{proof}

\begin{proof}[Proof of Theorem~\ref{main}]
Necessity follows from Lemma~\ref{reduction}. Under \eqref{compat}, Lemma~\ref{fixed} with $g=0$ gives a positive solution. If $|Z|=0$, every admissible $g$ in \eqref{representation} equals zero as an $L^p$ function, so uniqueness holds among all strong solutions. If $|Z|>0$, Proposition~\ref{same} proves the second assertion.
\end{proof}

\section{Selection by regularization}\label{sec:selection}

When $|Z|>0$, the source alone leaves the Laplacian on $Z$ undetermined. Adding a constant $\varepsilon>0$ to $a$ restores strict positivity of the diffusion coefficient. We ask which prescription on $Z$ survives as $\varepsilon$ tends to zero. Write $P_\varepsilon(H)$ for \eqref{P} with local coefficient $a+\varepsilon$ and source $H$, and keep $b$ fixed. We allow $H\in L^p(\Omega)$ here so that the size of a source perturbation is measured in the natural space for the Poisson equation.

\begin{proposition}\label{selection}
Suppose $h\geq0$, $h\not\equiv0$, and \eqref{compat} holds. Let $t_0$ be the root in Lemma~\ref{fixed} for $g=0$, and put $u_0=Gq_{t_0}$.
\begin{enumerate}
\item For every $\varepsilon>0$, $P_\varepsilon(h)$ has a unique strong solution $u_\varepsilon$. As $\varepsilon\downarrow0$, $\E(u_\varepsilon)\uparrow t_0$ and $u_\varepsilon\to u_0$ in $W^{2,p}(\Omega)$.
\item For every superharmonic strong solution $u$ of \eqref{P} there are nonnegative $h_\varepsilon\in L^p(\Omega)$ converging to $h$ in $L^p(\Omega)$ such that $u$ is the unique strong solution of $P_\varepsilon(h_\varepsilon)$ for every $\varepsilon>0$.
\end{enumerate}
\end{proposition}

\begin{proof}
We first locate the energy of the regularized solution. For a nonzero $H\geq0$ in $L^p(\Omega)$ set
\[
 F_{\varepsilon,H}(t)=\E\!\left(G\!\left(\frac{H}{a+\varepsilon+tb}\right)\right).
\]
The denominator is bounded below by $\varepsilon$. Dominated convergence gives continuity in $t$, and the comparison argument in Lemma~\ref{fixed} gives monotonic decrease in the weak sense. Since $F_{\varepsilon,H}(1)>0$, the sign argument of that lemma gives a unique positive root of $F_{\varepsilon,H}(t)=t$. Division by the coefficient determines the entire Poisson datum at this root, proving existence and uniqueness for $P_\varepsilon(H)$.

Now take $H=h$ and write $t_\varepsilon=\E(u_\varepsilon)$. For fixed $t>0$, the quotient increases almost everywhere to $q_t$ as $\varepsilon\downarrow0$, including on $Z$, where $h=0$ almost everywhere. It is bounded by $q_t$ and hence converges in $L^p$. By comparison and \eqref{energy},
\[
 F_{\varepsilon,h}(t)\uparrow\Phi_0(t).
\]
Ordering these functions orders their fixed points, so $t_\varepsilon$ increases as $\varepsilon$ decreases and $t_\varepsilon\leq t_0$. For $0<\delta<t_0$, $\Phi_0(t_0-\delta)>t_0-\delta$. The same strict inequality holds for $F_{\varepsilon,h}$ at $t_0-\delta$ for all sufficiently small $\varepsilon$. Its fixed point therefore belongs to $(t_0-\delta,t_0]$, proving $t_\varepsilon\to t_0$.

To pass from energies to profiles, observe that eventually $t_\varepsilon\geq t_0/2$. Then $h/(a+\varepsilon+t_\varepsilon b)$ is bounded almost everywhere by $q_{t_0/2}$ and converges almost everywhere to $q_{t_0}$. Dominated convergence in $L^p$ and the boundedness of $G:L^p\to X_p$ give the convergence asserted in the first part.

Finally, fix a superharmonic strong solution $u$ and set $f=-\Delta u$. Adding $\varepsilon$ to the local coefficient changes the product in \eqref{P} by exactly $\varepsilon f$. Thus $h_\varepsilon=h+\varepsilon f$ is a nonnegative, nonzero source for which $u$ solves $P_\varepsilon(h_\varepsilon)$, and $\|h_\varepsilon-h\|_p=\varepsilon\|f\|_p$. Uniqueness follows from the first paragraph.
\end{proof}

In particular, keeping the source fixed distinguishes the unique superharmonic profile of least energy. Allowing the source to vary by a term of order $\varepsilon$ in $L^p$ recovers every superharmonic profile. The approximating sources are smooth whenever $h$ and $-\Delta u$ are smooth.

\section{Examples}\label{sec:examples}

We first examine the two parts of the solvability criterion separately. An isolated common zero already tests the integrability requirement. A common zero set containing a ball allows smooth variations of the Laplacian, whereas a set with empty interior can impose rigidity on classical profiles. The last example isolates the effect of degeneracy at one prescribed energy.

\begin{example}[A sharp integrability threshold]
On $\Omega=(-1,1)$ take $a(x)=b(x)=|x|$ and $h(x)=|x|^{1-\gamma}$, with $0<\gamma<1$. Then $Z=\{0\}$ and $h/(a+b)=|x|^{-\gamma}/2$ away from zero. For the fixed exponent $p$, there is exactly one positive strong solution when $\gamma<1/p$. If $\gamma\geq1/p$, there is no solution in $X_p$. At the endpoint the integral in \eqref{compat} diverges logarithmically. Thus pointwise compatibility at the common zero does not suffice, while boundedness of the quotient would exclude the entire solvable range in this example.
\end{example}

We next choose smooth coefficients with a common region of vanishing diffusion. An explicit normalization will turn each local perturbation of a Poisson datum into a classical solution of the Kirchhoff equation.

\begin{example}[Smooth data and classical positive solutions]
Let $D$ be a ball compactly contained in a smooth bounded connected domain $\Omega$. Choose $c\in C^\infty(\overline\Omega)$ vanishing on $\overline D$ and strictly positive on its complement. For $D=B_\rho(x_0)$ one may take $c(x)=\eta(|x-x_0|^2-\rho^2)$, where $\eta(r)=e^{-1/r}$ for $r>0$ and $\eta(r)=0$ otherwise. Set $a=b=h=c$. The source is strictly positive wherever the diffusion acts. The ratio $a/b$ even equals one throughout $\Omega\setminus\overline D$.

Fix a smooth nonzero function $\psi\geq0$ compactly supported in $D$. For $s\geq0$ define $w_s=G(1+s\psi)$ and choose the unique $\alpha_s>0$ satisfying
\[
 \alpha_s+\alpha_s^3\int_\Omega |\nabla w_s|^2\dx=1.
\]
Then $u_s=\alpha_s w_s$ is smooth and positive in $\Omega$, and
\[
 -c(1+\E(u_s))\Delta u_s=c(1+s\psi)=c
\]
holds pointwise. Equality $u_s=u_r$ gives $\alpha_s=\alpha_r$ by comparing Laplacians outside $\overline D$. Comparing them where $\psi>0$ then yields $s=r$. This constructs uncountably many classical solutions with a nonnegative source and proportional coefficients.
\end{example}

The preceding construction uses an open ball to support a smooth perturbation. The next example shows exactly what can happen when $Z$ has positive measure but contains no ball.

\begin{example}[A common zero set with empty interior]
Let $K\subset[-1/2,1/2]$ be a closed nowhere dense set of positive measure, for instance a scaled Smith--Volterra--Cantor set. On $\Omega=(-1,1)$ take
\[
 a(x)=b(x)=h(x)=\operatorname{dist}(x,K).
\]
Here $Z=K$ and $h/(a+b)=1/2$ off $K$. Proposition~\ref{same} gives uncountably many positive strong solutions at every energy above $t_0$. In this example the distinction between strong and classical solutions can be made exact. If $u\in C^2(\Omega)\cap C^1(\overline\Omega)$ is a solution, then $-u''=1/(1+\E(u))$ on the dense open set $\Omega\setminus K$. Continuity of $u''$ extends this identity to all of $\Omega$. Thus $u=G1/(1+t)$, where $t(1+t)^2=\E(G1)$. This equation has exactly one positive root, and the resulting function is a classical solution. Hence there is exactly one classical solution alongside uncountably many strong ones.
\end{example}

\begin{remark}\label{rem:classical}
The example above separates strong solutions from classical ones. A classical solution has a continuous Laplacian. If $Z$ has empty interior, then, at fixed energy $t$, any such Laplacian is uniquely determined by the values of $h/(a+tb)$ for $-\Delta u$ on the dense set $\Omega\setminus Z$. This does not guarantee that a continuous extension exists, and continuity of the Laplacian cannot be assumed for general strong solutions. In the Cantor example the classical profile at its energy $t$ has $g=(1+t)^{-1}\ind_K$ in \eqref{representation}, not $g=0$. At any fixed energy, distinct strong solutions share the same Laplacian off $Z$, but their Laplacians differ on a subset of $Z$ of positive measure.
\end{remark}

We conclude with even data. At the least superharmonic energy, reflection leaves the unique profile fixed. Above that energy, we can prescribe the curvature on one side of the origin and obtain a second profile by reflection.

\begin{figure}[htbp]
\centering
\begin{tikzpicture}[x=4.5cm,y=5.3cm]
\fill[black!7] (-.5,0) rectangle (.5,.72);
\draw[->] (-1.07,0)--(1.12,0) node[right] {$x$};
\draw[->] (-1.0,-.008)--(-1.0,.74) node[above] {$u$};
\foreach \x/\lab in {-1/-1,-.5/{-1/2},0/0,.5/{1/2},1/1}
  \draw (\x,.008)--(\x,-.008) node[below] {$\scriptstyle\lab$};
\foreach \y in {.2,.4,.6} \draw (-1.012,\y)--(-.988,\y) node[left=2pt] {$\scriptstyle\y$};
\draw[blue!65!black,thick] (-1,0) .. controls (-0.8333333,0.1916639) and (-0.6666667,0.3624944) .. (-0.5000000,0.5124916) .. controls (-0.3333333,0.6624888) and (-0.1666667,0.6924882) .. (0.0000000,0.6024899) .. controls (0.1666667,0.5124916) and (0.3333333,0.4224933) .. (0.5000000,0.3324949) .. controls (0.6666667,0.2424966) and (0.8333333,0.1316650) .. (1.0000000,0.0000000);
\draw[red!70!black,thick,dashed] (-1,0) .. controls (-0.8333333,0.1316650) and (-0.6666667,0.2424966) .. (-0.5000000,0.3324949) .. controls (-0.3333333,0.4224933) and (-0.1666667,0.5124916) .. (0.0000000,0.6024899) .. controls (0.1666667,0.6924882) and (0.3333333,0.6624888) .. (0.5000000,0.5124916) .. controls (0.6666667,0.3624944) and (0.8333333,0.1916639) .. (1.0000000,0.0000000);
\end{tikzpicture}
\caption{Two positive profiles with energy $1$ for the same even source. The solid curve is $u_L$ and the dashed curve is $u_R(x)=u_L(-x)$. The shaded interval is $Z$. There the solid profile has nonzero curvature on the left half and the dashed profile on the right half.}\label{mirror}
\end{figure}
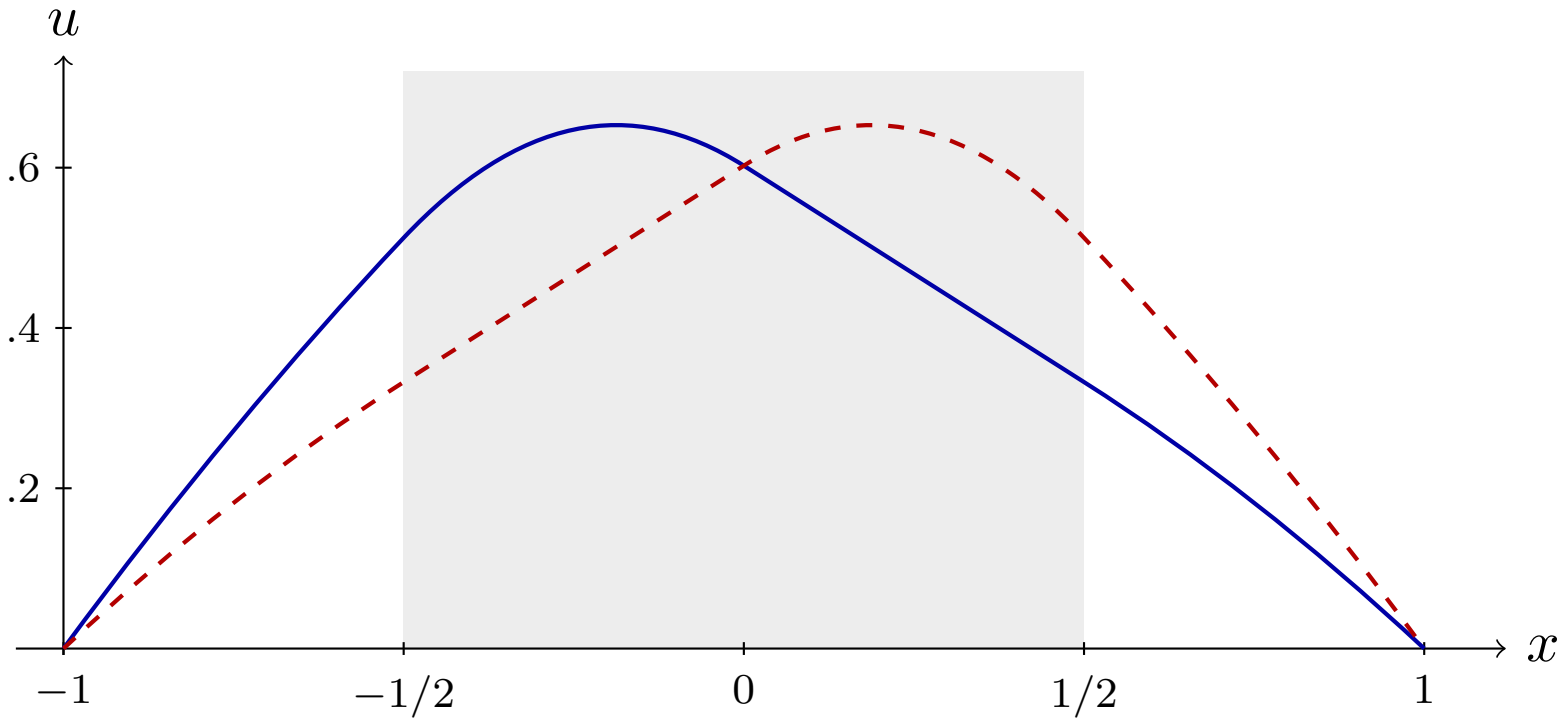

\begin{example}[Reflection symmetry at a prescribed energy]\label{reflection}
Let $\Omega=(-1,1)$, $Z=[-1/2,1/2]$, and $a=b=h=\operatorname{dist}(\,\cdot\,,Z)$. Fix $T>t_0$. The frozen datum is $q_T=(1+T)^{-1}\ind_{\Omega\setminus Z}$. Choose a nonzero $k_L\geq0$ in $L^p$ supported in $[-1/2,0]$ and put $k_R(x)=k_L(-x)$. One may, in particular, choose $k_L$ smooth with compact support in $(-1/2,0)$. By \eqref{quadratic} there is a unique $s>0$ for which $u_L=G(q_T+sk_L)$ has energy $T$. Reflection commutes with the Dirichlet inverse on $(-1,1)$ and preserves the energy. Hence
\[
 u_R(x)=u_L(-x)=G(q_T+sk_R)(x),\qquad \E(u_R)=\E(u_L)=T.
\]
Both profiles solve \eqref{P} and are positive. Their Laplacians differ on a subset of $Z$ of positive measure, so they are distinct and neither is even.

For Figure~\ref{mirror} we take $T=1$ and $k_L=\ind_{(-1/2,0)}$. To specify the curves exactly, let $v=Gq_1$ and $w=Gk_L$. For an interval $(l,r)\subset(-1,1)$, allowing $l=-1$ or $r=1$, direct integration of the Dirichlet equation gives
\[
 G\ind_{(l,r)}(x)=\frac{(1-l)^2-(1-r)^2}{4}(x+1)
 -\frac{(x-l)_+^2-(x-r)_+^2}{2},
 \qquad y_+=\max\{y,0\}.
\]
Using this formula on the three intervals carrying the data yields
\[
 \E(v+sw)=\frac1{48}+\frac{s}{16}+\frac{37s^2}{384}.
\]
In particular $\Phi_0(1)=1/48<1$, so $1>t_0$. The positive root of $37s^2+24s-376=0$ gives the amplitude in the figure. Thus both curves are determined by the same energy equation.
\end{example}

\section{Sources of arbitrary sign}\label{sec:signed}

When $h$ changes sign, comparison of the frozen data no longer orders their energies. Two questions remain. Can every prescription of the Laplacian on $Z$ still be realized? And, if $Z$ has positive measure, can one still prescribe the energy as well? For the first question it suffices to force the scalar consistency function to change sign. For the second we shall keep the energy fixed and vary the amplitude of the free datum.

\begin{proposition}\label{signed}
Let $h\in C(\overline\Omega)$ be nonzero, with arbitrary sign. Problem \eqref{P} admits a strong solution if and only if \eqref{compat} holds. Under \eqref{compat}, every $g\in L^p(\Omega)$ vanishing a.e. outside $Z$ occurs as $(-\Delta u)\ind_Z$ for at least one strong solution. In particular, if $|Z|>0$, there are uncountably many strong solutions.
\end{proposition}

\begin{proof}
Necessity was proved in Lemma~\ref{reduction}. Fix such a $g$ and let $v_t=G(q_t+g)$. By \eqref{domination}, $\E(v_t)$ is continuous for $t>0$ and bounded on $[1,\infty)$. It remains to control the energy near zero, where the positive and negative parts of $q_t$ could contribute with opposite signs.

By continuity, nontriviality and \eqref{compat}, there is a ball $D\Subset\Omega\setminus Z$ and a sign $\sigma\in\{-1,1\}$ such that $\sigma h>0$ on $D$. Indeed the open set where $h\ne0$ has positive measure and intersects the complement of $Z$. Choose a nonnegative, nonzero $\varphi\in C_c^\infty(D)$. For $0<t\leq1$, testing on $D$ gives
\[
 0<\int_D\frac{|h|\varphi}{a+b}\dx
 \leq \sigma\int_\Omega \nabla v_t\cdot\nabla\varphi\dx
 \leq \E(v_t)^{1/2}\|\nabla\varphi\|_2 .
\]
Thus $\E(v_t)-t$ is positive for sufficiently small $t$ and negative for sufficiently large $t$. At any zero, Lemma~\ref{reduction} gives the desired solution. If $|Z|>0$, the choices $g=s\ind_Z$, $s\geq0$, give distinct Laplacians on $Z$.
\end{proof}

The previous proposition leaves the energy dependent on the chosen datum. To prescribe it in advance, we start from the profile with zero datum on $Z$ and vary the datum along a ray until the required energy is attained.

\begin{corollary}\label{large}
Assume the hypotheses of Proposition~\ref{signed}, \eqref{compat}, and $|Z|>0$. There exists $T_*\geq1$ such that, for every $T>T_*$, problem \eqref{P} has uncountably many strong solutions of energy $T$.
\end{corollary}

\begin{proof}
For $t\geq1$, \eqref{domination} gives $\|q_t\|_p\leq\|q_1\|_p$. Since $G:L^p\to H^1_0(\Omega)$ is bounded, we may take $T_*=\max\{1,\sup_{t\geq1}\E(Gq_t)\}$. Fix $T>T_*$ and write $v=Gq_T$. For every nonzero $k\in L^p$ vanishing almost everywhere off $Z$, put $w=Gk$. Then
\[
 \E(v+sw)-T=\E(w)s^2+2s\int_\Omega k v\dx+\E(v)-T.
\]
Its leading coefficient is positive and its constant term is negative. Its roots therefore have opposite signs, whatever the sign of the mixed term. At the unique positive root $s$, Lemma~\ref{reduction} yields a solution of energy $T$ with datum $sk$ on $Z$. Choosing the pairwise nonproportional functions $k_r$ from the proof of Proposition~\ref{same} produces uncountably many different data and hence uncountably many solutions.
\end{proof}

For the strictly positive coefficients considered in \cite{JRS}, fixing the energy determines the entire Poisson datum. Distinct solutions for a given source therefore occur at distinct energies. In the present problem, a common zero set of positive measure leaves part of that datum free at every positive energy. Proposition~\ref{same} identifies precisely the levels at which this freedom produces distinct superharmonic profiles for a nonnegative source. Corollary~\ref{large} shows that multiplicity at a fixed level persists for sources of arbitrary sign at all sufficiently large energies.

\section{The geometry of the frozen zero set}\label{sec:geometry}

For nonnegative coefficients, freezing the energy always leaves the same set $Z$ available for prescribing the Laplacian. Two changes in the hypotheses test the role of this observation. We first allow the coefficients to be unbounded and show that the same set still governs uniqueness. We then keep both coefficients smooth and allow $b$ to be negative. In this case the set on which the Laplacian is free can appear at just one energy.

\subsection{Measurable nonnegative coefficients}

In the proof of Theorem~\ref{main}, it is the quotient of the source by the frozen coefficient that is used as a Poisson datum. This suggests imposing integrability directly on the quotient. We state the resulting extension for the same almost-everywhere product equation and the same space $X_p$ as before.

\begin{proposition}\label{measurable}
Let $a,b:\Omega\to[0,\infty)$ be measurable and finite almost everywhere, and let $h\in L^p(\Omega)$ be nonnegative and nonzero. Define $Z=\{a=b=0\}$ up to null sets. Problem \eqref{P} admits a strong solution if and only if \eqref{compat} holds. Under this condition, if $|Z|=0$ there is exactly one strong solution and it is positive. If $|Z|>0$, the energies of the superharmonic strong solutions form $[t_0,\infty)$, with one such solution at $t_0$ and uncountably many at each $T>t_0$. All these superharmonic solutions are positive.
\end{proposition}

\begin{proof}
For each fixed $t>0$, nonnegativity yields, almost everywhere,
\[
 \min\{1,t\}(a+b)\leq a+tb\leq \max\{1,t\}(a+b).
\]
If $u\in X_p$ solves \eqref{P}, then $t=\E(u)>0$. On $Z$ the product vanishes, and off $Z$ the upper bound gives $|h|/(a+b)\leq\max\{1,t\}|\Delta u|$. This proves necessity. Conversely, under \eqref{compat}, the lower bound gives \eqref{domination} for the quotient $q_t$ of Lemma~\ref{reduction}. Thus $q_t\in L^p$, depends continuously on $t>0$ by dominated convergence, and is nonincreasing pointwise almost everywhere. It is nonzero since $h$ is nonzero and vanishes almost everywhere on $Z$.

Division on $\Omega\setminus Z$ and multiplication on $\Omega$ now give exactly \eqref{representation}. Both operations are pointwise almost everywhere since the coefficients are finite there. For $g\geq0$ supported on $Z$, the energy comparison in Lemma~\ref{fixed} applies to the ordered Poisson data $q_t+g$ and yields a unique fixed point. If $|Z|=0$, every admissible prescription vanishes. If $|Z|>0$, the quadratic identity \eqref{quadratic} applies to each nonnegative direction supported on $Z$, so the argument of Proposition~\ref{same} gives the asserted energy range and multiplicities. Positivity follows from the strong maximum principle for the Poisson problem.
\end{proof}

\subsection{Multiplicity at an isolated prescribed energy}

We now keep the source nonnegative and the local coefficient equal to one. For $b<0$, the frozen coefficient $1+tb$ vanishes where $-1/b=t$. We choose one level set of this function to contain an interval and all its other finite level sets to have measure zero. Placing the source where $b=0$ then makes it possible to determine every admissible energy.

\begin{theorem}\label{isolated}
Let $0<e<T_*$. On $I=(-2,2)$ there exist smooth coefficients $a\equiv1$, $b\leq0$ and a nonzero nonnegative $h\in C_c^\infty(I)$ such that the set of energies of all strong solutions of \eqref{P} is exactly $\{e,T_*\}$. At energy $e$ there is a unique solution. At energy $T_*$ there are uncountably many positive superharmonic classical solutions. At both realized energies the frozen coefficient is nonnegative throughout $I$.
\end{theorem}

\begin{proof}
We first arrange that the prescribed source determines a profile of energy $e$ independently of $b$. Choose an even smooth cutoff $0\leq\eta\leq1$ equal to one on $D=[-1/2,1/2]$, strictly decreasing on $(1/2,1)$ and zero for $|x|\geq1$. Such a transition is obtained by integrating a positive smooth bump on $(1/2,1)$, flat at both endpoints, and normalizing its integral. Set $b=-\eta/T_*$. For nonzero $H\in C_c^\infty((1,2))$, $H\geq0$, set $h=(e/\E(GH))^{1/2}H$ and $v=Gh$, where $G$ is the Dirichlet inverse on $I$. Then $\E(v)=e$ and $b$ vanishes on the support of $h$.

To exclude further energies, fix $t>0$ and consider $1-(t/T_*)\eta$. If $t<T_*$ this coefficient is positive everywhere. If $t>T_*$ its zero set consists of two points. In either case, division almost everywhere gives $-u''=h$ for any solution with energy $t$: the coefficient equals one on the support of $h$ and the quotient vanishes elsewhere. Thus $u=v$, forcing $t=e$. Conversely $v$ solves the product equation at its own energy and is positive.

It remains to realize $T_*$ while retaining the same source. At this energy the frozen coefficient equals $1-\eta$ and vanishes on $D$. For any nonzero $k\geq0$ in $C_c^\infty((-1/2,1/2))$, put $w=Gk$. The profiles $v+sw$ satisfy the frozen product equation for every $s\geq0$. To impose the energy constraint, observe that
\[
 \E(v+sw)=e+2s\int_D kv\dx+s^2\E(w).
\]
Since $v>0$ in $I$, the expression increases strictly from $e$ to infinity. Exactly one $s>0$ gives energy $T_*$. Nonproportional choices of $k$ give distinct second derivatives, hence distinct profiles. Taking positive linear combinations of two nonzero bumps with disjoint supports supplies uncountably many such directions. The profiles are smooth, positive and superharmonic. Finally $1-(e/T_*)\eta>0$ and $1-\eta\geq0$ on $I$.
\end{proof}

In Theorem~\ref{isolated} the coefficients have no common zero. The interval on which the Laplacian is free appears only at $T_*$. In the scalar Kirchhoff law of \cite{SS}, a zero of the law affects the whole domain. Here the location of the zero set at the prescribed energy allows the source to remain strictly positive elsewhere.

\section{Point degeneracy for solutions with measure Laplacian}\label{sec:measure}

We return to nonnegative coefficients and ask whether a null common zero set can carry information about a solution. In $X_p$, changing an $L^p$ datum at one point leaves its Dirichlet solution unchanged. In one dimension, a point mass instead gives a finite-energy Dirichlet profile with a jump in its derivative. This allows us to determine precisely how many nonnegative point masses can be accommodated by one prescribed energy.

Let $I=(-1,1)$ and let $Z$ be either $\{0\}$ or $\{-r,r\}$ with $0<r<1$. Put $a=b=h=c$, where $c(x)=\operatorname{dist}(x,Z)$. In this section a solution is a function $u\in H^1_0(I)$ for which $\mu=-u''$ in distributions is a finite Radon measure and
\[
 (1+\E(u))c\,\mu=c\,dx
\]
as measures on $I$. Multiplication is well defined since $c$ is continuous and bounded. We consider superharmonic solutions, that is, $\mu\geq0$. Write $G$ for the Dirichlet inverse acting also on finite measures. Indeed, point evaluation and integration against a finite measure are bounded on $H^1_0(I)$ by the one-dimensional Sobolev inequality, so the weak Dirichlet problem has a unique solution there.

For either choice of $Z$, division off $Z$ fixes the same absolutely continuous part of the datum. Thus both cases have the same threshold energy. To distinguish them above that threshold, we must count the possible distributions of the remaining mass.

\begin{proposition}\label{atoms}
Let $t_c>0$ be the unique root of $t_c(1+t_c)^2=\E(G1)$. For either choice of $Z$, the superharmonic solutions with measure Laplacian have energy range $[t_c,\infty)$ and the unique profile at $t_c$ is $G1/(1+t_c)$. If $Z=\{0\}$, each $T>t_c$ supports exactly one superharmonic profile. If $Z=\{-r,r\}$, each $T>t_c$ supports uncountably many. All these profiles are positive. In both examples the original strong problem has exactly one solution, at energy $t_c$.
\end{proposition}

\begin{proof}
Fix $T>0$. On $I\setminus Z$, cancellation of $c$ gives $\mu=dx/(1+T)$, as is seen first on compact subsets where $c$ is bounded below. A finite nonnegative measure concentrated on $Z$ is a sum of nonnegative point masses. Consequently every superharmonic frozen profile has datum
\[
 \mu=\frac{dx}{1+T}+\sum_{z\in Z}m_z\delta_z,\qquad m_z\geq0,
\]
and every such datum solves the frozen equation. The profile with zero atomic mass is $v_T=G1/(1+T)>0$. Its energy is $\E(G1)/(1+T)^2$, which meets the line $T$ exactly at $t_c$.

To impose the energy constraint for a nonzero atomic part, write that part uniquely as $s\nu$, where $s>0$ is its total mass and $\nu$ is a probability measure on $Z$. With $w=G\nu$, testing the two Dirichlet equations gives
\[
 \E(v_T+sw)=\E(v_T)+2s\int_Z v_T\,d\nu+s^2\E(w).
\]
The linear coefficient is strictly positive and $\E(w)>0$. Thus adding any positive atomic mass raises the energy. For $T<t_c$ the base energy already exceeds $T$; at $T=t_c$ only zero atomic mass is possible. For $T>t_c$ there is exactly one positive amplitude for each $\nu$. A single point supports only one probability measure. For two points, $\nu=\theta\delta_{-r}+(1-\theta)\delta_r$, $0\leq\theta\leq1$, and different values of $\theta$ yield different normalized atomic parts. Hence the profiles are distinct. They are positive since $v_T>0$ and the Dirichlet inverse of a nonnegative measure is nonnegative, by testing with the negative part. Finally, a strong solution has an $L^p$ second derivative, so it has no atoms. Division off the finite set $Z$ then gives $u=v_T$ and $T=t_c$.
\end{proof}

For $T>t_c$, a mass $m_z$ corresponds to the derivative jump $u'(z+)-u'(z-)=-m_z$. With one point the energy determines the jump. With two points its distribution between the two locations remains free even after the energy has been fixed.

\end{document}